\documentclass[10pt]{amsart}
\usepackage{amssymb,graphicx}
\usepackage{mathrsfs, bbm, slashed}
\usepackage{color}
\usepackage{enumerate}
\usepackage[textwidth=15cm, textheight=22.7cm, centering]{geometry}
\usepackage[utf8]{inputenc}
\usepackage[colorlinks=true,citecolor=blue,linkcolor=blue]{hyperref}

\newcommand{\R}{\mathbb{R}}
\newcommand{\C}{\mathbb{C}}

\newcommand{\sA}{\mathscr{A}}

\newcommand{\sL}{\mathscr{L}}
\newcommand{\sH}{\mathscr{H}}
\newcommand{\sK}{\mathscr{K}}

 \newcommand{\psido}{$\Psi$DO}
 \newcommand{\psidos}{$\Psi$DOs}

\def\Xint#1{\mathchoice
{\XXint\displaystyle\textstyle{#1}}%
{\XXint\textstyle\scriptstyle{#1}}%
{\XXint\scriptstyle\scriptscriptstyle{#1}}%
{\XXint\scriptscriptstyle\scriptscriptstyle{#1}}%
\!\int}
\def\XXint#1#2#3{{\setbox0=\hbox{$#1{#2#3}{\int}$}
\vcenter{\hbox{$#2#3$}}\kern-.5\wd0}}
\def\dashint{\Xint-}

\newcommand{\bint}{\ensuremath{\dashint}}
\newcommand{\op}{\operatorname} 

\newcommand{\Sp}{\op{Sp}}
\newcommand{\tr}{\op{tr}}

\newcommand{\End}{\op{End}}

\newcommand{\scal}[2]{\ensuremath{\left\langle #1 | #2 \right\rangle}} 
\newcommand{\acou}[2]{\ensuremath{\left\langle #1 , #2 \right\rangle}} 
\newcommand{\bigscal}[2]{\ensuremath{\big\langle #1 | #2 \big\rangle}} 
\newcommand{\bigacou}[2]{\ensuremath{\big\langle #1 , #2 \big\rangle}} 

\newcommand{\dom}{\op{dom}}

\numberwithin{equation}{section}

\newtheorem{theorem}{Theorem}[section]
\newtheorem{proposition}[theorem]{Proposition}

\newtheorem{lemma}[theorem]{Lemma}

\newtheorem{theoremalph}{Theorem}
\newtheorem{corollaryalph}[theoremalph]{Corollary}

\theoremstyle{definition}
\newtheorem{definition}[theorem]{Definition}

\theoremstyle{remark}
\newtheorem{remark}[theorem]{Remark}

\newcommand{\LlogL}{L\!\log\!L}

\newcommand{\shD}{\slashed{D}}
\newcommand{\shS}{\slashed{S}}

\title{A Noncommutative Geometric Approach to Birman--Solomyak's Weyl Laws, with Applications to Connes' Trace Theorem}
\date{}

\author{Rapha\"el Ponge}
 \address{Department of Mathematics and Statistics, University of Wyoming, Laramie, WY, USA}
 \address{Department of Mathematics and Statistics, University of Ottawa, Canada}
 \email{ponge.math@icloud.com}

\subjclass[2020]{Primary 58J40, 35P20; Secondary 58B34, 58J42, 47B10, 47G30}

\begin{document}
\begin{abstract}
We give a new proof of the Weyl laws of Birman--Solomyak for negative order pseudodifferential operators on closed manifolds. The proof relies on noncommutative geometry. Namely, the algebra of zeroth order pseudodifferential operators gives rise to a spectral triple, to which we apply the spectral asymptotics for Birman--Schwinger operators on noncommutative manifolds established in a previous paper. We actually obtain the Weyl laws for suitable closures of the spaces of pseudodifferential operators. As a consequence of these Weyl laws, we obtain a version of Connes' trace theorem for the closures of the spaces of pseudodifferential operators of critical order. It subsumes the recent extension by Kordyukov--Sukochev--Zanin.
\end{abstract}

\maketitle 

%\tableofcontents

\section{Introduction}\label{chap:Intro}
Noncommutative geometry and semiclassical analysis are two important fields within the broader area of quantum theory. Recently, bridges between them have been emerging (see, e.g.,~\cite{MSZ:LMP22, Po:MPAG22, Po:JNCG23, Ro:JST22, SZ:FAA23}). In~\cite{Po:Part1} we established semiclassical Weyl laws and extensions of Connes' integration formula for a vast class of noncommutative manifolds. This extends prior results of McDonald--Sukochev--Zanin~\cite{MSZ:LMP22}.

This paper is a sequel to~\cite{Po:Part1}. We explain how its main results, and more precisely the spectral asymptotics for Birman--Schwinger operators, lead to a new proof of the Weyl laws of Birman--Solomyak~\cite{BS:VLU77, BS:VLU79, BS:SMJ79} for negative order pseudodifferential operators on closed manifolds. The approach consists in replacing the algebra of smooth functions by the algebra of zeroth order pseudodifferential operators in the standard spectral triple associated with a closed Riemannian manifold. As a consequence of Birman--Solomyak's Weyl laws, we obtain a version of Connes' trace theorem~\cite{Co:CMP88} for the closures of the spaces of pseudodifferential operators of critical order. It subsumes the recent version by Kordyukov--Sukochev--Zanin~\cite{KSZ:JNCG24}. Extensions of Connes' trace theorem in other directions, to operators involving $\LlogL$-Orlicz potentials or singular measures, were obtained in~\cite{Po:MPAG22, Ro:JST22}. Further applications of the results of~\cite{Po:Part1} are given in the companion papers~\cite{Po:Open, Po:Carnot}.

\subsection{Background} 
In noncommutative geometry, the role of the integral is played by (normalized) positive traces  on the weak trace class $\sL_{1,\infty}$, and more especially Dixmier traces (see~\cite{Co:NCG}). An operator $A\in \sL_{1,\infty}$ is then called \emph{measurable} if it takes the same value on all Dixmier traces. Equivalently, $A$ is measurable if and only if
\begin{equation*}
 \bint A := \lim_{N\rightarrow \infty}  \frac{1}{\log N}\sum_{j<N} \lambda_j(A)\ \text{exists}, 
\end{equation*}
where $\{\lambda_j(A)\}$ is an eigenvalue sequence for $A$ (see~\cite{LSZ:Book, Po:JNCG23}). The limit $\bint A$ is precisely the NC integral of $A$. A stronger notion of measurability (called \emph{strong measurability}) further requires $A$ to take the same value on \emph{all normalized positive traces}. 

For instance, if $(M^n,g)$ is a closed Riemannian manifold with (positive) Laplace operator $\Delta_g$, then Connes' integration formula~\cite{Co:CMP88} asserts that, for every $f\in C^\infty(M)$, the operator $f\Delta_g^{-n/2}$ is strongly measurable, with 
\begin{equation*}
 \bint f\Delta_g^{-\frac{n}{2}}= c(n) \int_M f(x) d\nu_g(x), 
\end{equation*}
where $c(n)$ is some constant and $\nu_g(x)$ is the Riemannian measure. This shows that the NC integral recaptures the Riemannian measure. 

This notion of strong measurability is closely related to Weyl laws for eigenvalues of operators in weak Schatten classes. Namely, if $T=T^*\in \sL_{1,\infty}$, we say that $T$ is \emph{spectrally measurable} if the limits $\lim_{j\rightarrow \infty} j\lambda_j^\pm(T)$ both exist, in which case we have 
\begin{equation*}
 \bint T = \lim_{j \rightarrow \infty} j\lambda_j^+(T)- \lim_{j \rightarrow \infty} j\lambda_j^{-}(T). 
\end{equation*}
Spectral measurability implies strong measurability (see, e.g., \cite{Po:JNCG23}), but the converse does not hold.

The Weyl laws for Birman--Schwinger operators form the backbone of the operator-theoretic approach to semiclassical analysis of Birman--Solomyak~\cite{BS:FAA70, BS:AMST89} and Simon~\cite{Si:TAMS76}. In the case of a closed Riemannian manifold $(M^n,g)$, for any real-valued potential $V(x)$ which is continuous (or even in some $L^p$-space), the Birman--Schwinger principle relates Weyl laws for the Birman--Schwinger operators $K_V^{(q)}(\lambda):=\Delta_g^{-q/2}(V-\lambda)\Delta_g^{-q/2}$, $q>0$, $\lambda \in \R$, to semiclassical Weyl laws for fractional Schr\"odinger operators $H_V^{(q)}(h):=h^{2q}\Delta_g^{q}+V$. Namely, if $N(H_V^{(q)}(h);\lambda)$, $\lambda\in \R$, is the counting function of $H_V^{(q)}(h)$, then
\begin{align*}
 \lim_{h\rightarrow 0^+} h^n N\big(H_V^{(q)}(h);\lambda\big) = \lim_{j\rightarrow \infty} j\lambda_j^{-}\big(K_V^{(q)}(\lambda)\big)^{\frac{n}{2q}}
 = c(n) \int_M \left(V(x)-\lambda\right)_{-}^{\frac{n}{2q}} d\nu_g(x). 
\end{align*}
The first equality is the Birman--Schwinger principle. The second equality follows from the Weyl laws of Birman--Solomyak~\cite{BS:VLU77, BS:VLU79, BS:SMJ79} for negative order \psidos. For $q=1$ this recovers the semiclassical Weyl law of Colin de Verdi\`ere~\cite{CdV:DM79} without remainder term. 

\subsection{Birman--Solomyak's Weyl laws}\label{sec:Intro-CM}
Suppose that $M^n$ is a closed manifold and $E$ a vector bundle over $M$. Given any $m\in \R$, we denote by $L^2_m(M,E)$ the Sobolev space of $W^{m,2}$-sections of $E$, and by $\Psi^m(M,E)$ the space of \psidos\ of order $m$ on $M$ acting on sections of $E$. Every $P\in \Psi^m(M,E)$ uniquely extends to a bounded operator $P:L^2_{m/2}(M,E)\rightarrow L^2_{-m/2}(M,E)$. Let $\overline{\Psi^m(M,E)}$ be the closure of $\Psi^m(M,E)$ in $\sL(L^2_{m/2}(M,E), L^2_{-m/2}(M,E))$. The principal symbol map $\sigma_m:\Psi^m(M,E)\rightarrow C^\infty(S^*M; \pi^*\End(E))$ uniquely extends to a continuous linear map $\sigma_m:\overline{\Psi^m(M,E)}\rightarrow C(S^*M;\pi^*\End(E))$, where $S^*M\stackrel{\pi}{\rightarrow}M$ is the cosphere bundle of $M$ (see~\cite{AS:IEO1, Ho:PSPM67}). 

As we shall explain, the main results of~\cite{Po:Part1} (and more precisely the part on spectral asymptotics for Birman--Schwinger operators) enable us to get a new proof of the following result of Birman--Solomyak~\cite{BS:VLU77, BS:VLU79, BS:SMJ79}. 

\begin{theoremalph}[Birman--Solomyak~\cite{BS:VLU77, BS:VLU79, BS:SMJ79}] \label{thm.Intro.Bir-Sol}
 Let $P\in \overline{\Psi^m(M,E)}$, $m<0$, and set $q=|m|$. We have
\begin{gather}\label{eq:Intro.Bir-Sol1} 
  \lim_{j\rightarrow \infty} j^{\frac{q}n} \mu_j(P)=\bigg[ \frac1{n} (2\pi)^{-n} \int_{S^*M} \tr_E\big[ |\sigma_m(P)(x,\xi)|^{\frac{n}{q}} \big]dx d\xi\bigg]^{\frac{q}{n}},\\
   \lim_{j\rightarrow \infty} j^{\frac{q}n} \lambda^\pm_j(P)= \bigg[\frac1{n} (2\pi)^{-n} \int_{S^*M} \tr_E\big[ \sigma_m(P)(x,\xi)_\pm^{\frac{n}{q}} \big] dx d\xi\bigg]^{\frac{q}n} \ (\textup{if}\ P^*=P).
   \label{eq:Intro.Bir-Sol2}
\end{gather}
\end{theoremalph}

In~\cite{BS:VLU77, BS:VLU79} Birman--Solomyak established the Weyl laws above for compactly supported pseudodifferential operators on $\R^n$ under very low regularity assumptions on the symbols. Furthermore, the symbols are allowed to be anisotropic. This was extended to classical \psidos\ on closed manifolds in~\cite{BS:SMJ79}. Unfortunately, the key technical details are rather involved and exposed in a compressed manner in the Russian article~\cite{BS:VLU79}, the translation of which remains unavailable. We refer to~\cite{AA:FAA96, An:FAA86, An:MUSSRS90, BY:JSM84, DR:LNM87, Gr:CPDE14, Iv:Springer19, Ro:JST22, RS:EMS21} for various generalizations and applications of Birman--Solomyak's  Weyl laws. ``Soft proofs'' of these Weyl laws were recently presented in~\cite{Po:JNCG23}.  

In~\cite{BS:SMJ79, Po:JNCG23} the Weyl laws~(\ref{eq:Intro.Bir-Sol1})--(\ref{eq:Intro.Bir-Sol2}) are stated for operators in $\Psi^m(M,E)$, instead of operators in the closure $\overline{\Psi^m(M,E)}$. We observe that the extension of these asymptotics to $\overline{\Psi^m(M,E)}$ is an immediate consequence of the perturbation theory of Birman--Solomyak~\cite{BS:FAA70, BS:Book} and the continuous extension of the principal symbol map to $\overline{\Psi^m(M,E)}$ (see also~\cite[\S2.3]{Po:Part1} for a review of Birman--Solomyak's perturbation theory). 

As mentioned above, spectral asymptotics of the form~(\ref{eq:Intro.Bir-Sol1})--(\ref{eq:Intro.Bir-Sol2}) imply integration formulas (see, e.g., \cite[Proposition~5.12]{Po:JNCG23}). In our current setting, Birman--Solomyak's Weyl laws imply the following extension of Connes' trace theorem~\cite{Co:CMP88}. 

\begin{corollaryalph}\label{cor:Intro.Connes-Trace}
For every $P\in \overline{\Psi^{-n}(M,E)}$, the operators $P$ and $|P|$ are spectrally measurable, with
 \begin{gather}\label{eq:Intro.Connes-Trace1}
 \bint P= \frac1{n} (2\pi)^{-n} \int_{S^*M} \tr_E\big[\sigma_{-n}(P)(x,\xi) \big] dx d\xi,  \\
\bint |P|= \frac1{n} (2\pi)^{-n} \int_{S^*M} \tr_E\big[|\sigma_{-n}(P)(x,\xi)| \big] dx d\xi.
\label{eq:Intro.Connes-Trace2} 
\end{gather}
\end{corollaryalph}

The original version of Connes' trace theorem in~\cite{Co:CMP88} is only about the Dixmier-measurability of the operators in $\Psi^{-n}(M,E)$ and the integration formula~(\ref{eq:Intro.Connes-Trace1}). The Weyl laws of Birman--Solomyak actually give spectral measurability, which is a much stronger property. 
Moreover, the measurability properties of $|P|$ in Corollary~\ref{cor:Intro.Connes-Trace} are not covered by the original version of Connes' trace theorem in~\cite{Co:CMP88}, since in general if $P\in \Psi^{-n}(M,E)$, then $|P|$ need not be a \psido.

Let $D_E=\sqrt{1+(\nabla^E)^*\nabla^E}$, where $\nabla^E$ is some Hermitian connection on $E$. It is known that $(C^\infty(M,\End(E)), L^2(M,E), D_E)$ is an $n$-summable spectral triple. This type of spectral triple was used in~\cite{Po:Part1}. What we further observe is that by replacing $C^\infty(M,\End(E))$ by the larger algebra $\Psi^0(M,E)$ we still have an $n$-summable spectral triple, 
\begin{equation}\label{eq:Bir-Sol.ST}
 \left( \Psi^0(M,E), L^2(M,E), D_E\right). 
\end{equation}
As a special case of the Weyl law for elliptic pseudodifferential operators, for every positive invertible operator $A\in \Psi^0(M,E)$, we have
\begin{equation*}
 \lambda_j\left(A(D_E)^2A\right)\sim j^{\frac2{n}} \tau\left[A^{-n}\right]^{-\frac{2}{n}}, 
\end{equation*}
where 
\begin{equation*}
 {\tau}\left[A\right]:= \frac{1}{n} (2\pi)^{-n}\int_{S^*M} \tr_E\left[\sigma_0(A)(x,\xi)\right]|\xi|_g^{-n} dxd\xi
\end{equation*}
(see Proposition~\ref{eq:Bir-Sol.Weyl-law}). This enables us to apply the main results of~\cite{Po:Part1} to the spectral triple~(\ref{eq:Bir-Sol.ST}). We focus on the spectral asymptotics~(\ref{eq:Part1.Spectral-asymp1})--(\ref{eq:Part1.Spectral-asymp2}) (see Theorem~\ref{thm:CM.Bir-Sol-A}). Given any operator $A\in \overline{\Psi^0(M,E)}$ and $q>0$, we have
\begin{equation}
 \label{eq:Intro.Bir-Sol-A1}
 \begin{aligned}
  \lim_{j\rightarrow \infty} j^{\frac{q}n} \mu_j\big((D_E)^{-\frac{q}{2}}A(D_E)^{-\frac{q}{2}}\big) & = \lim_{j\rightarrow \infty} j^{\frac{q}n} \mu_j\big(A(D_E)^{-q}\big)\\
  & =\bigg[ \frac1{n} (2\pi)^{-n} \int_{S^*M} \tr_E\big[ |\sigma_0(A)(x,\xi)|^{\frac{n}{q}} \big]|\xi|_g^{-n} dx d\xi\bigg]^{\frac{q}{n}}.
 \end{aligned}
\end{equation}
If in addition $A$ is selfadjoint, then
\begin{equation}
   \lim_{j\rightarrow \infty} j^{\frac{q}n} \lambda^\pm_j\big((D_E)^{-\frac{q}{2}}A(D_E)^{-\frac{q}{2}}\big)= \bigg[\frac1{n} (2\pi)^{-n} \int_{S^*M} \tr_E\big[ \sigma_0(A)(x,\xi)_\pm^{\frac{n}{q}} \big] |\xi|_g^{-n}dx d\xi\bigg]^{\frac{q}n}. 
   \label{eq:Intro.Bir-Sol-A2}
\end{equation}
For the operators $A(D_E)^{-q}$ the asymptotics~(\ref{eq:Intro.Bir-Sol-A1}) recover and extend recent results of Sukochev--Yang--Zanin~\cite[Theorem~1.2]{SYZ:JNCG26}, which deal with the scalar case where $D_E=(1+\Delta_g)^{1/2}$ (see Section~\ref{subsec:CM.SYZ}). 

If $m<0$ and $q=|m|$, then the map $A\rightarrow (D_E)^{-q/2}A(D_E)^{-q/2}$ gives an isomorphism from $\Psi^0(M,E)$ onto $\Psi^{m}(M,E)$. This extends to a unique isometric isomorphism from $\overline{\Psi^0(M,E)}$ onto $\overline{\Psi^{m}(M,E)}$. We then observe that under this isomorphism the spectral asymptotics~(\ref{eq:Intro.Bir-Sol-A1})--(\ref{eq:Intro.Bir-Sol-A2}) for $(D_E)^{-q/2}A(D_E)^{-q/2}$ precisely give the Birman--Solomyak Weyl laws~(\ref{eq:Intro.Bir-Sol1})--(\ref{eq:Intro.Bir-Sol2}). This proves Theorem~\ref{thm.Intro.Bir-Sol}. 

In addition, the integration formulas~(\ref{eq:Part1.Int-form1})--(\ref{eq:Part1.Int-form2}) for the spectral triple~(\ref{eq:Bir-Sol.ST}) provide us with an enhancement of the version of Connes' trace theorem of Kordyukov--Sukochev--Zanin~\cite{KSZ:JNCG24} (see Proposition~\ref{prop:Bir-Sol.integration-PsiDOsA}). For the operators $(D_E)^{-n/2}A(D_E)^{-n/2}$ the version we get is actually equivalent to Corollary~\ref{cor:Intro.Connes-Trace} (see Remark~\ref{rmk:Bir-Sol.Equiv-Int-form-CorD}). 

Finally, for the sake of completeness, we also explain that a slight elaboration of the original arguments of Connes~\cite{Co:CMP88} allows us to get a weaker version of Corollary~\ref{cor:Intro.Connes-Trace} (see Proposition~\ref{prop:Bir-Sol.Connes-Trace}). That version actually implies the version of Connes' trace theorem of Kordyukov--Sukochev--Zanin. 

\subsection{Organization of the paper}
The rest of the paper is organized as follows. In Section~\ref{sec:Part1}, we recall the main results of~\cite{Po:Part1} on spectral asymptotics and integration formulas for spectral triples. In Section~\ref{sec:Bir-Sol.asymptotics}, we show that these results apply to the spectral triple~(\ref{eq:Bir-Sol.ST}), and we derive from the main results of~\cite{Po:Part1} spectral asymptotics for this spectral triple. We also compare the singular value asymptotics thus obtained with the results of Sukochev--Yang--Zanin~\cite{SYZ:JNCG26}. In Section~\ref{sec:Bir-Sol.proof}, we explain how these spectral asymptotics give Birman--Solomyak's Weyl laws in the form of Theorem~\ref{thm.Intro.Bir-Sol}. In Section~\ref{sec:Bir-Sol.Connes}, we derive the corresponding integration formulas and discuss the relationship with Connes' trace theorem and its various versions.

\subsection*{Acknowledgements}
The author wishes to thank Magnus Goffeng, Yuri Kordyukov,  Edward McDonald, Grigori Rozenblum, and Fedor Sukochev for discussions related to the subject matter of this article. The research for this article was partially funded by NSFC grant No.~11971328 (China).

\section{Spectral Asymptotics for Spectral Triples}\label{sec:Part1}
In this section, we recall the main results of~\cite{Po:Part1} on spectral asymptotics and integration formulas for spectral triples. 

\subsection{Spectral triples}
In the framework of noncommutative geometry, noncommutative manifolds are represented by \emph{spectral triples} $(\sA,\sH,D)$, where $\sA$ is a (unital) $*$-algebra represented by bounded operators on the Hilbert space $\sH$ and $D$ is an unbounded selfadjoint operator on $\sH$ with compact resolvent such that the commutators $[D,a]$, $a\in \sA$, are bounded. The notion of dimension is replaced by $p$-summability, in the sense that $D^{-1}$ lies in the weak Schatten class $\sL_{p,\infty}$. That is, 
\begin{equation*}
 \mu_j(D^{-1})=\op{O}\big(j^{-\frac{1}{p}}\big) \qquad \text{as}\ j\rightarrow \infty, 
\end{equation*}
where $\mu_0(D^{-1})\geq \mu_1(D^{-1}) \geq \cdots $ are the singular values of $D^{-1}$, i.e., the eigenvalues of its absolute value $|D^{-1}|$. 

The main prototype of a spectral triple is the Dirac spectral triple $(C^\infty(M), L^2(M,\shS),\shD)$ associated with any closed Riemannian spin manifold $M^n$. A closely related example is the square-root Laplacian spectral triple $(C^\infty(M),L^2(M),\sqrt{\Delta_g})$. In both cases we have $n$-summable spectral triples with $n=\dim M$.

\subsection{Spectral asymptotics and integration formulas}\label{subsec:Intro.Part1} 
Let $(\sA, \sH, D)$ be a $p$-summable spectral triple, and let $\overline{\sA}$ be the closure of $\sA$ in $\sL(\sH)$; this is a $C^*$-algebra. Denote by 
$\sA_{++}$ the cone of positive invertible elements of $\sA$. For every $a\in \sA_{++}$, the operator $aD^2a$ has a non-negative discrete spectrum, and so we can arrange its eigenvalues as a non-decreasing sequence, 
\begin{equation*}
 \lambda_0\left(aD^2a\right) \leq \lambda_1\left(aD^2a\right) \leq \lambda_2\left(aD^2a\right) \leq \cdots,
\end{equation*}
where each eigenvalue is repeated according to multiplicity. We assume that, for all $a\in \sA_{++}$, we have
\begin{equation}\label{eq:Intro.conf-Weyl}
 \lim_{j\rightarrow \infty}j^{-\frac{2}{p}}\lambda_j\big(aD^2a\big)= \tau\big[a^{-p}\big]^{-\frac{2}{p}}, 
\end{equation}
where $\tau:\overline{\sA}\rightarrow \C$ is a given positive linear map (which does not depend on $a$). This spectral condition is called \emph{Condition~(W)} in~\cite{Po:Part1}. This amounts to requiring to have Weyl laws for conformal deformations of the square $D^2$, where conformal deformation is meant in the sense of Connes--Moscovici~\cite{CM:Twisted}.

\begin{theorem}[{\cite[Proposition~A and Theorem~C]{Po:Part1}}]\label{thm:Intro.Main-Part1}
 If Condition~(W) is satisfied, then the following results hold. 
 \begin{enumerate}
 \item[(1)] \textbf{\emph{Spectral Asymptotics}}. Given any $q>0$, for every $a\in \overline{\sA}$, we have
 \begin{gather}
 \label{eq:Part1.Spectral-asymp1}
 \begin{aligned}
 \lim_{j\rightarrow \infty}j^{\frac{q}{p}} \mu_j\big(|D|^{-\frac{q}{2}}a|D|^{-\frac{q}{2}}\big) & = \lim_{j\rightarrow \infty}j^{\frac{q}{p}} \mu_j\big(a|D|^{-q}\big) = \tau\left[|a|^{\frac{p}{q}}\right]^{\frac{q}{p}},
 \end{aligned}\\
 \label{eq:Part1.Spectral-asymp2}
 \lim_{j\rightarrow \infty} j^{\frac{q}{p}} \lambda_j^\pm\big(|D|^{-\frac{q}{2}}a|D|^{-\frac{q}{2}}\big) =\tau\left[\big(a_\pm\big)^{\frac{p}{q}}\right]^{\frac{q}{p}} \quad (\text{if}\ a^*=a). 
\end{gather}
Here $a_\pm=\frac12(|a|\pm a)$ are the positive/negative parts of $a$.\smallskip 
 
\item[(2)] \textbf{\emph{Integration formulas}}. For any $a\in  \overline{\sA}$, the operators 
$a|D|^{-p}$ and $|D|^{-p/2}a|D|^{-p/2}$, as well as their absolute values, are spectrally measurable, with
 \begin{gather}\label{eq:Part1.Int-form1}
 \bint a|D|^{-p} = \bint |D|^{-\frac{p}{2}}a|D|^{-\frac{p}{2}}=\tau\big[a\big],\\
  \bint \big| a|D|^{-p}\big| = \bint \big| |D|^{-\frac{p}{2}}a|D|^{-\frac{p}{2}}\big|=  \tau\left[ |a|\right]. 
  \label{eq:Part1.Int-form2}
\end{gather}
\end{enumerate}
\end{theorem}

Unlike in~\cite{MSZ:LMP22}, the above theorem holds for any summability degree $p>0$ and without extra regularity assumptions on the spectral triple. Note also that (2) is a direct consequence of (1) (see, e.g.,~\cite{Po:JNCG23}). 

Applying Theorem~\ref{thm:Intro.Main-Part1} requires two steps: 
\begin{enumerate}
 \item Construct a spectral triple $(\sA, \sH,D)$. In particular, it is crucial to establish boundedness of the commutators $[D,a]$, $a\in \sA$. 
 
 \item Verify that Condition~(W) is satisfied.
\end{enumerate}

Criteria of Tauberian type for Condition~(W) are given in~\cite{Po:Part1, Po:Part2}. In this paper, we shall check Condition~(W) directly from Weyl laws for elliptic pseudodifferential operators.

\section{Spectral Asymptotics on Closed Manifolds}\label{sec:Bir-Sol.asymptotics} 
In this section, we show that the spectral triple $(\Psi^0(M,E), L^2(M,E), D_E)$ satisfies Condition~(W). By using the results of~\cite{Po:Part1} this enables us to obtain spectral asymptotics for the operators $(D_E)^{-q/2}A(D_E)^{-q/2}$ and $A(D_E)^{-q}$, where $A$ ranges over the closure of $\Psi^0(M,E)$ in $\sL(L^2(M,E))$ (Theorem~\ref{thm:CM.Bir-Sol-A}). We also compare these asymptotics with recent results of Sukochev--Yang--Zanin~\cite{SYZ:JNCG26}. 

\subsection{The spectral triple $(\Psi^0(M,E), L^2(M,E), D_E)$}
Suppose that $M^n$ is a closed Riemannian manifold equipped with a smooth measure and $E$ is a Hermitian vector bundle over $M$. 
We denote by $\Psi^m(M,E)$, $m\in \R$, the space of classical \psidos\ of order $m$ on $M$ acting on the sections of $E$. We let
\begin{equation*}
 \sigma_m: \Psi^m(M,E)\longrightarrow C^\infty\left(S^*M; \pi^*\End(E)\right) 
\end{equation*}
be the \emph{principal symbol map} on $\Psi^m(M,E)$. Here $S^*M=(T^*M\setminus 0)/ \R^*_+$ is the cosphere bundle of $M$ and $\pi^*\End(E)$ is the pullback of the algebra bundle $\End(E)$ by the canonical submersion $\pi:S^*M\rightarrow M$. We recall that 
\begin{gather*}
 \sigma_{m_1+m_2}(P_1P_2)=\sigma_{m_1}(P_1)\sigma_{m_2}(P_2), \qquad P_j\in \Psi^{m_j}(M,E),\\
 \sigma_m(P^*)=\sigma_m(P)^*, \qquad P\in \Psi^m(M,E). 
\end{gather*}
In addition, we have an exact sequence, 
\begin{equation}\label{eq:CM.exact-sequence-symb}
 0 \longrightarrow \Psi^{m-1}(M,E) \longrightarrow \Psi^{m}(M,E) \stackrel{\sigma_m}{\longrightarrow} C^\infty\left(S^*M; \pi^*\End(E)\right)  \longrightarrow 0. 
\end{equation}

In what follows we let $\nabla^E$ be a Hermitian connection on $E$,  and set 
\begin{equation*}
 D_E:=\sqrt{1+(\nabla^E)^*\nabla^E}. 
\end{equation*}
Thus,  $D_E$ is a first order elliptic \psido\ such that $\sigma_1(D_E)(x,\xi)=|\xi|_g \op{id}_{E_x}$. In addition, it has a positive spectrum, and hence is invertible. In fact, for all $m\in \R$, the power $(D_E)^m$ is a \psido\ of order $m$ with 
\begin{equation*}
 \sigma_m\big((D_E)^m\big)(x,\xi)= \sigma_1(D_E)(x,\xi)^m= |\xi|^m_g \op{id}_{E_x}. 
\end{equation*}

For $s\geq 0$, we let $L^2_s(M,E)=W^{s,2}(M,E)$ be the $W^{s,2}$-Sobolev space of sections of $E$. Equivalently, this is the Sobolev space with Bessel potential $(D_E)^s=(1+(\nabla^E)^*\nabla^E)^{s/2}$, i.e.,  
\begin{equation*}
 L^2_s(M,E):=\left\{u\in L^2(M,E); \ (D_E)^su\in L^2(M,E)\right\}. 
\end{equation*}
We then equip $L^2_s(M,E)$ with the Hilbert norm, 
\begin{equation}\label{eq:CM.norm-sHs}
 \|u\|_{(s)}=\left\|(D_E)^su\right\|, \qquad u \in L^2_s(M,E). 
\end{equation}
Note that $L^2_0(M,E)=L^2(M,E)$. In addition, the closure of $D_E$ is a selfadjoint operator on $L^2(M,E)$ whose domain is $L^2_1(M,E)$. 

For $s<0$, we define $ L^2_s(M,E)$ to be the antilinear dual of $L^2_{-s}(M,E)$. Note that we have a continuous embedding $L^2(M,E)\hookrightarrow L^2_s(M,E)$ given by 
\begin{equation}\label{eq:CM.embedding-L2-sHs}
 \acou{u}{v}=\scal{u}{v}, \qquad u\in L^2(M,E), \quad v\in L^2_{-s}(M,E), 
\end{equation}
where $\acou{\cdot}{\cdot}:L^2_s(M,E)\times L^2_{-s}(M,E)\rightarrow \C$ is the duality pairing. 

Recall that if $P\in \Psi^{m}(M,E)$, $m\in \R$, then, for every $s\in \R$, it uniquely extends to a continuous linear operator, 
\begin{equation}\label{eq:CM.Sobolev-reg-PsiDOs}
 P:L^2_{s+m}(M,E) \longrightarrow L^2_s(M,E). 
\end{equation}
In particular, we see that  $\Psi^0(M,E)$ is a unital $*$-subalgebra of $\sL(L^2(M,E))$. 

Our approach is partly based on the following observation. 

\begin{lemma}
 The following triple
 \begin{equation*}
 \left(\Psi^0(M,E), L^2(M,E), D_E\right)
\end{equation*}
is an $n$-summable spectral triple. 
\end{lemma}
\begin{proof}
This result is a mere consequence of the principal symbol of $D_E$ being scalar. We only need to show that if $A\in \Psi^0(M,E)$, then $A(\dom(D_E))\subseteq \dom(D_E)$, and the commutator $[D_E, A]$ is bounded. Here $\dom(D_E)=L^2_1(M,E)$, and so it follows from~(\ref{eq:CM.Sobolev-reg-PsiDOs}) for $s=1$ and $m=0$ that $A(\dom(D_E))\subseteq \dom(D_E)$. 

It remains to show that $[D_E,A]=D_EA-AD_E$ is bounded. Here $D_EA$ is a first order \psido\ with principal symbol, 
\begin{equation*}
 \sigma_1(D_EA)(x,\xi)=\sigma_1(D_E)(x,\xi) \sigma_0(A)(x,\xi)=|\xi|_g\sigma_0(A)(x,\xi). 
\end{equation*}
Likewise, $AD_E$ is a first order \psido\ with principal symbol, 
\begin{equation*}
 \sigma_1(AD_E)(x,\xi)=\sigma_0(A)(x,\xi)\sigma_1(D_E)(x,\xi)=|\xi|_g\sigma_0(A)(x,\xi). 
\end{equation*}
In particular, we see that $ \sigma_1(D_EA)=\sigma_1(AD_E)$. Therefore, if we regard the commutator $[D_E,A]=D_EA-AD_E$ as a \psido\ of order~$\leq 1$, then 
we have $\sigma_1([D_E,A])=\sigma_1(D_EA)-\sigma_1(AD_E)=0$. The exactness of the sequence~(\ref{eq:CM.exact-sequence-symb}) then ensures that $[D_E,A]$ has order~$\leq 0$, and hence is bounded. This completes the proof.  
\end{proof}

In what follows we denote by $\overline{\Psi^0(M,E)}$ the closure of $\Psi^0(M,E)$ in  $\sL(L^2(M,E))$. This is a unital $C^*$-subalgebra of $\sL(L^2(M,E))$. Note also that $\overline{\Psi^0(M,E)}$ contains the closed ideal $\sK$ of compact operators on $L^2(M,E)$, since any such operator is the norm-limit of finite-rank smoothing operators. 

As in~\cite{KSZ:JNCG24}, another key ingredient of our approach is the following well-known result. 

\begin{lemma}\label{lem:CM.extension-sigma0}
 The principal symbol map $\sigma_0:\Psi^0(M,E)\rightarrow C^\infty\left(S^*M; \pi^*\End(E)\right)$ uniquely extends to a unital $C^*$-algebra map, 
 \begin{equation*}
 \sigma_0: \overline{\Psi^0(M,E)}\longrightarrow C\left(S^*M; \pi^*\End(E)\right), 
\end{equation*}
where $C\left(S^*M; \pi^*\End(E)\right)$ is the $C^*$-algebra of continuous sections of $\pi^*\End(E)$. This fits into the following exact sequence of $C^*$-algebras, 
\begin{equation}\label{eq:CM.exact-sequence-symbC*}
 0 \longrightarrow \sK \longrightarrow \overline{\Psi^{0}(M,E)} \stackrel{\sigma_0}{\longrightarrow} C\left(S^*M; \pi^*\End(E)\right)  \longrightarrow 0. 
\end{equation}
\end{lemma}

\begin{remark}
 The above result is stated by Atiyah--Singer in~\cite[p.~512]{AS:IEO1}. It follows from a more general result of H\"ormander~\cite[Theorem~3.3]{Ho:PSPM67} (see also~\cite[Corollary~6.1]{KN:CPAM65} and~\cite[\S11.1]{Se:TAMS65}). The result in~\cite{Ho:PSPM67} is stated for scalar \psidos\ on an open subset of $\R^n$. However, as pointed out by H\"ormander, the result continues to hold for \psidos\ acting on sections of vector bundles over manifolds (see~\cite[Remark, p.~159]{Ho:PSPM67}). 
\end{remark}

\begin{remark}\label{rmk:CM.exact-sequence-KSZ}
 Recently, Kordyukov--Sukochev--Zanin~\cite{KSZ:JNCG24}  constructed a $C^*$-subalgebra $\Pi_M$ of $\overline{\Psi^0(M)}$ that provides a $C^*$-extension of $C(S^*M)$ by the compact operators of the same form as~(\ref{eq:CM.exact-sequence-symbC*}) (see Theorem~1.4 in~\cite{KSZ:JNCG24}). It is not shown in~\cite{KSZ:JNCG24} that $\Pi_M=\overline{\Psi^0(M)}$, but this follows from a straightforward application of the Five Lemma. 
\end{remark}

\begin{remark}
 As $\overline{\Psi^0(M,E)}$ is a unital $C^*$-subalgebra of $\sL(L^2(M,E))$, the spectrum in $\overline{\Psi^0(M,E)}$ of any $A\in \overline{\Psi^0(M,E)}$ agrees with its spectrum in $\sL(L^2(M,E))$. We shall denote either spectrum by $\Sp(A)$. 
\end{remark}

The fact that $\sigma_0: \overline{\Psi^0(M,E)}\rightarrow C(S^*M; \pi^*\End(E))$ is a unital $C^*$-algebra map has the following consequences. 

\begin{lemma}
 Let $A\in \overline{\Psi^0(M,E)}$. The following hold. 
 \begin{enumerate}
 \item[(i)] For all $(x,\xi)\in S^*M$, we have
 \begin{equation}\label{eq:CM.symb-spectra}
  \Sp\left( \sigma_0(A)(x,\xi)\right) \subseteq \Sp\left(\sigma_0(A)\right) \subseteq \Sp(A). 
\end{equation}

\item[(ii)] If $A$ is normal, then, given any function $f\in C(\Sp(A))$, for all $(x,\xi)\in S^*M$, we have
\begin{equation}\label{eq:CM.symb-funct-cal}
 \sigma_0\left(f(A)\right)(x,\xi)=f(\sigma_0(A))(x,\xi)=f(\sigma_0(A)(x,\xi)). 
\end{equation}
\end{enumerate}
\end{lemma}

\begin{remark}
 The first inclusion in~(\ref{eq:CM.symb-spectra}) and the first equality in~(\ref{eq:CM.symb-funct-cal}) are direct consequences of the symbol map $\sigma_0$ being a $C^*$-algebra map. In particular, it increases spectra and is compatible with the continuous functional calculus. The other inclusion and the other equality follow from the fact that the evaluation map $\sigma \rightarrow \sigma(x,\xi)$ is a  $C^*$-algebra map as well. 
\end{remark}

\subsection{Condition (W) and spectral asymptotics} 
We are now in a position to check Condition~(W). The main ingredient is the following Weyl law. 

\begin{proposition}\label{eq:Bir-Sol.Weyl-law}
 Given any $A\in \Psi^0(M,E)_{++}$, as $j\rightarrow \infty$ we have
 \begin{equation}\label{eq:CM.Weyl-law-ADA}
 \lambda_j\left(A(D_E)^2A\right)\sim j^{\frac2{n}} \left[ \frac{1}{n} (2\pi)^{-n}\int_{S^*M} \tr_E\left[\sigma_0(A)(x,\xi)^{-n}\right]|\xi|_g^{-n} dxd\xi\right]^{-\frac{2}{n}}. 
\end{equation}
\end{proposition}
\begin{proof}
By assumption $A$ is an invertible positive element of $\overline{\Psi^0(M,E)}$, and so this is a positive invertible operator in $\sL(L^2(M,E))$. The fact that $A$ is selfadjoint ensures that $\sigma_0(A)(x,\xi)$ is a Hermitian endomorphism of $E_x$ for all $(x,\xi)\in S^*M$. Moreover, as $A$ is a positive invertible operator, its spectrum is positive, and so there is $c>0$ such that $\Sp(A)\subseteq  [c,\infty)$. Combining this with~(\ref{eq:CM.symb-spectra}) shows that $\Sp( \sigma_0(A)(x,\xi))\subseteq [c,\infty)$. It then follows that $\sigma_0(A)(x,\xi)\geq c$ for all $(x,\xi)\in S^*M$, and hence $A$ is elliptic. 

Bearing this in mind, we see that $A(D_E)^2A$ is a positive operator on $L^2(M,E)$. This is also an operator in $\Psi^2(M,E)$ whose principal symbol satisfies
\begin{equation*}
 \sigma_2\left(A(D_E)^2A\right)(x,\xi)=\sigma_0(A)(x,\xi)^2|\xi|_g^2 \geq c^2|\xi|_g^2. 
\end{equation*}
In particular, $\sigma_2\left(A(D_E)^2A\right)(x,\xi)$ is positive-definite for $\xi\neq 0$, and so $A(D_E)^2A$ is a positive elliptic \psido. It then satisfies the classical Weyl law for such operators (see, e.g., \cite{DG:IM75, Gu:AIM85}). Namely, as $j\rightarrow \infty$ we have
\begin{equation*}
 \lambda_j\left(A(D_E)^2A\right)\sim j^{\frac2{n}} \left[ \frac{1}{n} (2\pi)^{-n}\int_{S^*M} \tr_E\left[\sigma_2(A(D_E)^2A)(x,\xi)^{-\frac{n}{2}}\right] dxd\xi\right]^{-\frac{2}{n}}. 
\end{equation*}
As $\sigma_2(A(D_E)^2A)(x,\xi)=\sigma_0(A)(x,\xi)^2|\xi|^2_g$ we get the Weyl law~(\ref{eq:CM.Weyl-law-ADA}). The proof is complete. 
\end{proof}

In what follows, we let $\hat{\tau}:C(S^*M;\pi^*\End(E))\rightarrow \C$ be the linear form defined by
\begin{equation}\label{eq:CM-htau}
 \hat{\tau}(u):= \frac{1}{n} (2\pi)^{-n}\int_{S^*M} \tr_E\left[u(x,\xi)\right]|\xi|_g^{-n} dxd\xi, \qquad u\in C(S^*M;\pi^*\End(E)). 
\end{equation}
This is a positive linear form on $C(S^*M;\pi^*\End(E))$. Moreover, if $A\in \Psi^0(M,E)_{++}$, then by using~(\ref{eq:CM.symb-funct-cal}) we can reformulate the Weyl law~(\ref{eq:CM.Weyl-law-ADA}) in the following form, 
\begin{equation*}
 \lim_{j\rightarrow \infty} j^{-\frac2{n}} \lambda_j\left(A(D_E)^2A\right)= \hat{\tau}\left(\sigma_0(A)^{-n}\right)^{-\frac{2}{n}}= \hat{\tau}\left(\sigma_0(A^{-n})\right)^{-\frac{2}{n}}. 
 \end{equation*}
This shows that Condition~(W) is satisfied with
\begin{equation*}
 \tau(A):= \hat{\tau}\left(\sigma_0(A)\right), \qquad A\in \overline{\Psi^0(M,E)}. 
\end{equation*}

As Condition~(W) holds, the main results of~\cite{Po:Part1} apply. In particular, we have the following spectral asymptotics. 

\begin{theorem}\label{thm:CM.Bir-Sol-A}
 Let $A\in \overline{\Psi^0(M,E)}$. For every $q>0$, the following hold.  
\begin{enumerate}
 \item We have
 \begin{equation}\label{eq:CM.Bir-Sol-muA} 
 \begin{aligned}
  \lim_{j\rightarrow \infty} j^{\frac{q}n} \mu_j\big((D_E)^{-\frac{q}{2}}A(D_E)^{-\frac{q}{2}}\big) & = \lim_{j\rightarrow \infty} j^{\frac{q}n} \mu_j\big(A(D_E)^{-q}\big)\\
  & =\bigg[ \frac1{n} (2\pi)^{-n} \int_{S^*M} \tr_E\big[ |\sigma_0(A)(x,\xi)|^{\frac{n}{q}} \big]|\xi|_g^{-n} dx d\xi\bigg]^{\frac{q}{n}}.
 \end{aligned}
 \end{equation}

\item If $A$ is selfadjoint, then 
\begin{equation}\label{eq:CM.Bir-Sol-selfadjointA}
  \lim_{j\rightarrow \infty} j^{\frac{q}n} \lambda^\pm_j\big((D_E)^{-\frac{q}{2}}A(D_E)^{-\frac{q}{2}}\big)= \bigg[\frac1{n} (2\pi)^{-n} \int_{S^*M} \tr_E\big[ \sigma_0(A)(x,\xi)_\pm^{\frac{n}{q}} \big] |\xi|_g^{-n}dx d\xi\bigg]^{\frac{q}n}.
\end{equation}
\end{enumerate} 
\end{theorem}
\begin{proof}
 Let $A\in \overline{\Psi^0(M,E)}$ and $q>0$. The spectral asymptotics~(\ref{eq:Part1.Spectral-asymp1})--(\ref{eq:Part1.Spectral-asymp2}) then give
\begin{gather*}
 \lim_{j\rightarrow \infty} j^{\frac{q}n} \mu_j\big((D_E)^{-\frac{q}{2}}A(D_E)^{-\frac{q}{2}}\big)= \lim_{j\rightarrow \infty} j^{\frac{q}n} \mu_j\big(A(D_E)^{-q}\big) = \tau\left[|A|^{\frac{n}{q}}\right]^{\frac{q}{n}},\\
 \lim_{j\rightarrow \infty} j^{\frac{q}n} \lambda^\pm_j\big((D_E)^{-\frac{q}{2}}A(D_E)^{-\frac{q}{2}}\big) =\tau\left[\big(A_\pm\big)^{\frac{n}{q}}\right]^{\frac{q}{n}} \quad (\text{if}\ A^*=A). 
\end{gather*}
Combining this with~(\ref{eq:CM.symb-funct-cal}) proves the result. 
 \end{proof}

\subsection{Comparison with the results of Sukochev--Yang--Zanin}\label{subsec:CM.SYZ}
In this subsection, we compare Theorem~\ref{thm:CM.Bir-Sol-A} with the singular value asymptotics of Sukochev--Yang--Zanin~\cite[Theorem~1.2]{SYZ:JNCG26}. In what follows, we identify continuous sections over $S^*M=(T^*M\setminus 0)/\R^*_+$ with sections over $T^*M\setminus 0$ that are homogeneous of degree~$0$, and we equip $T^*M$ with its Liouville measure $dxd\xi$. 

\begin{lemma}\label{lem:CM.TM-SM}
 For every $u\in C(S^*M; \pi^*\End(E))$, we have
 \begin{equation}\label{eq:integration-Gaussian}
 \iint_{T^*M} \tr_E\big[u(x,\xi)\big]e^{-|\xi|^2_g} dxd\xi = \frac12\Gamma\Big(\frac{n}{2}\Big)  \int_{S^*M}\tr_E\big[u(x,\xi)\big]|\xi|_g^{-n}dxd\xi. 
\end{equation}
\end{lemma}
\begin{proof}
 Let $u\in C(S^*M; \pi^*\End(E))$. By definition of the Liouville measure of $S^*M$, we have
 \begin{align*}
  \iint_{T^*M} \tr_E\big[u(x,\xi)\big]e^{-|\xi|^2_g} dxd\xi &= \int_{S^*M}\bigg(\int_0^\infty\tr_E\big[u(x,t\xi)\big]e^{-t^2|\xi|^2_g}t^{n-1}dt\bigg)dxd\xi\\ 
  & =   \int_{S^*M}\tr_E\big[u(x,\xi)\big]\bigg(\int_0^\infty t^{n-1} e^{-t^2|\xi|^2_g}dt\bigg)dxd\xi. 
\end{align*}
Note that
\begin{equation*}
 \int_0^\infty t^{n-1} e^{-t^2|\xi|^2_g}dt=|\xi|_g^{-n}\int_0^\infty t^{n-1} e^{-t^2}dt=\frac12\Gamma\big(\frac{n}{2}\big)|\xi|_g^{-n}.  
\end{equation*}
 Therefore, we obtain~(\ref{eq:integration-Gaussian}), proving the result. 
\end{proof}

Suppose now that $E$ is the trivial line bundle and $\nabla^E$ is the trivial connection, so that $D_E=(1+\Delta_g)^{1/2}$. Given $p>0$, set $q=np^{-1}$. In this case the asymptotics~(\ref{eq:CM.Bir-Sol-muA}) for the operators $A(D_E)^{-q}$ give
\begin{equation}\label{eq:CM.SYZ}
 \lim_{j\rightarrow \infty} j^{\frac{1}{p}} \mu_j\big(A(1+\Delta_g)^{-\frac{n}{2p}}\big)=\bigg[ \frac1{n} (2\pi)^{-n} \int_{S^*M} |\sigma_0(A)(x,\xi)|^{p} |\xi|_g^{-n} dx d\xi\bigg]^{\frac{1}{p}}, \qquad A\in \overline{\Psi^0(M)}. 
\end{equation}
Combining this with Lemma~\ref{lem:CM.TM-SM} we may rewrite~(\ref{eq:CM.SYZ}) in the form, 
\begin{equation*}
 \lim_{j\rightarrow \infty} j^{\frac{1}{p}} \mu_j\big(A(1+\Delta_g)^{-\frac{n}{2p}}\big)=\bigg[ \frac{(2\pi)^{-n}}{\Gamma\big(\frac{n}{2}+1\big)} \iint_{T^*M} |\sigma_0(A)(x,\xi)|^{p}e^{-|\xi|^2_g} dxd\xi\bigg]^{\frac1{p}}. 
\end{equation*}
As the $C^*$-algebra $\Pi_M$ of~\cite{KSZ:JNCG24} agrees with $\overline{\Psi^0(M)}$ (see Remark~\ref{rmk:CM.exact-sequence-KSZ}), this is precisely the form of the singular value asymptotics of Sukochev--Yang--Zanin~\cite[Theorem~1.2]{SYZ:JNCG26}. Note that Theorem~\ref{thm:CM.Bir-Sol-A} further deals with operators acting on sections of vector bundles, and it also provides us with spectral asymptotics for the operators $(D_E)^{-q/2}A(D_E)^{-q/2}$, including asymptotics for their positive and negative eigenvalues when $A$ is selfadjoint.

\section{Proof of Theorem~\ref{thm.Intro.Bir-Sol}}\label{sec:Bir-Sol.proof} 
In this section, we explain how to deduce Theorem~\ref{thm.Intro.Bir-Sol} from Theorem~\ref{thm:CM.Bir-Sol-A}. Throughout this section we let $m<0$. 

It follows from~(\ref{eq:CM.Sobolev-reg-PsiDOs}) that every operator $P\in \Psi^m(M,E)$ uniquely extends to a continuous linear operator, 
\begin{equation*}
 P:L^2_{m/2}(M,E)\longrightarrow L^2_{|m|/2}(M,E). 
\end{equation*}
Therefore, we may regard $\Psi^m(M,E)$ as a subspace of $\sL(L^2_{m/2}(M,E),L^2_{|m|/2}(M,E))$. This leads to the following definition.

 \begin{definition}
 $\overline{\Psi^{m}(M,E)}$ is the closure of $\Psi^{m}(M,E)$ in $\sL(L^2_{m/2}(M,E),L^2_{|m|/2}(M,E))$. 
\end{definition}

One advantage of taking the closure in $\sL(L^2_{m/2}(M,E),L^2_{|m|/2}(M,E))$ is that this Banach space carries a natural isometric antilinear involution. Namely, 
thanks to the (anti-)duality between $L^2_{|m|/2}(M,E)$ and $L^2_{m/2}(M,E)$, every operator $T\in \sL(L^2_{m/2}(M,E),L^2_{|m|/2}(M,E))$ has an adjoint $T^*$ in $\sL(L^2_{m/2}(M,E),L^2_{|m|/2}(M,E))$ defined by 
\begin{equation}\label{eq:CM.involution-sHm}
 \acou{u}{T^*v}=\overline{\acou{v}{Tu}}, \qquad u,v\in L^2_{m/2}(M,E). 
\end{equation}
Here $\acou{\cdot}{\cdot}:L^2_{m/2}(M,E)\times L^2_{|m|/2}(M,E)\rightarrow \C$ is the duality pairing. We then get an antilinear isometric involution on 
$\sL(L^2_{m/2}(M,E),L^2_{|m|/2}(M,E))$. 

 If $P\in \Psi^{m}(M,E)$, then this adjoint agrees with $P^*$ on $C^\infty(M,E)$. Indeed, by using~(\ref{eq:CM.embedding-L2-sHs}) we see that, 
 for all $u,v\in L^2(M,E)$, we have
\begin{equation*}
 \acou{u}{P^*v}=\scal{u}{P^*v}=\scal{Pu}{v}=\overline{\scal{v}{Pu}}=\overline{\acou{v}{Pu}}. 
\end{equation*}
Therefore, we get the following result. 

\begin{lemma}
 The antilinear involution $P\rightarrow P^*$ of $\Psi^m(M,E)$ uniquely extends to an isometric antilinear involution on $\overline{\Psi^m(M,E)}$ satisfying~(\ref{eq:CM.involution-sHm}). 
\end{lemma}

In addition, the definition~(\ref{eq:CM.norm-sHs}) of the norm of $L^2_{|m|/2}(M,E)$ implies we have an isometric linear isomorphism, 
\begin{equation*}
 (D_E)^{\frac{|m|}{2}}: L^2_{|m|/2}(M,E)\longrightarrow  L^2(M,E).
\end{equation*}
By duality we get an isometric linear isomorphism $(D_E)^{\frac{|m|}{2}}: L^2(M,E)\rightarrow L^2_{m/2}(M,E)$ such that
\begin{equation}\label{eq:CM.DE-isomorphism-dual}
 \bigacou{(D_E)^{\frac{|m|}{2}}u}{v}=\bigscal{u}{(D_E)^{\frac{|m|}{2}}v}, \qquad u\in L^2(M,E), \quad v\in L^2_{|m|/2}(M,E). 
 \end{equation}
As a result we get an isometric linear isomorphism, 
\begin{gather*}
 \Phi_m: \sL\big(L^2_{m/2}(M,E), L^2_{|m|/2}(M,E)\big) \longrightarrow \sL(L^2(M,E)), \\
  \Phi_m(T):=(D_E)^{\frac{|m|}2}T(D_E)^{\frac{|m|}2}, \qquad T\in \sL\big(L^2_{m/2}(M,E), L^2_{|m|/2}(M,E)\big). 
\end{gather*}

\begin{lemma}
 $\Phi_m$ is a $*$-isomorphism, i.e., 
 \begin{equation*}
\Phi_m(T^*)=\Phi_m(T)^* \qquad \forall T\in \sL(L^2_{m/2}(M,E), L^2_{|m|/2}(M,E)).  
\end{equation*}
 \end{lemma}
\begin{proof}
Let $T\in \sL(L^2_{m/2}(M,E), L^2_{|m|/2}(M,E))$. Given any $u,v\in L^2(M,E)$, we have
\begin{equation*}
 \scal{\Phi_m(T^*)u}{v}=\bigscal{(D_E)^{\frac{|m|}{2}}T^*(D_E)^{\frac{|m|}{2}}u}{v}= \overline{\bigscal{v}{(D_E)^{\frac{|m|}{2}}T^*(D_E)^{\frac{|m|}{2}}u}}.
\end{equation*}
In view of~(\ref{eq:CM.involution-sHm}) and~(\ref{eq:CM.DE-isomorphism-dual}) we see that $\scal{v}{(D_E)^{|m|/2}T^*(D_E)^{|m|/2}u}$ is equal to
\begin{equation*}
 \bigacou{(D_E)^{\frac{|m|}{2}}v}{T^*(D_E)^{\frac{|m|}{2}}u} =\overline{ \bigacou{(D_E)^{\frac{|m|}{2}}u}{T(D_E)^{\frac{|m|}{2}}v}}= 
 \overline{ \bigscal{u}{(D_E)^{\frac{|m|}{2}}T(D_E)^{\frac{|m|}{2}}v}}. 
\end{equation*}
As $\scal{u}{(D_E)^{|m|/2}T(D_E)^{|m|/2}v}=\scal{u}{\Phi_m(T)v}=\scal{\Phi_m(T)^*u}{v}$, we get 
\begin{equation*}
  \scal{\Phi_m(T^*)u}{v}= \overline{\bigscal{v}{(D_E)^{\frac{|m|}{2}}T^*(D_E)^{\frac{|m|}{2}}u}}=\bigscal{\Phi_m(T)^*u}{v}. 
\end{equation*}
This shows that $\Phi_m(T^*)=\Phi_m(T)^*$, proving the result. 
\end{proof}

If $P\in \Psi^m(M,E)$, then $\Phi_m(P)=(D_E)^{|m|/2}P(D_E)^{|m|/2}\in \Psi^0(M,E)$. Conversely, if $A$ is any operator in $\Psi^0(M,E)$, then $A=\Phi_m(P)$, with $P=(D_E)^{m/2}A(D_E)^{m/2}\in \Psi^m(M,E)$. Thus, 
\begin{equation*}
 \Phi_m(\Psi^m(M,E))=\Psi^0(M,E). 
\end{equation*}
As $\Phi_m$ is an isometric $*$-isomorphism, it then induces an isometric $*$-isomorphism, 
\begin{equation*}
 \Phi_m: \overline{\Psi^{m}(M,E)}\longrightarrow \overline{\Psi^{0}(M,E)}. 
\end{equation*}

At the level of principal symbols, if $P\in \Psi^m(M,E)$, then 
\begin{equation*}
 \sigma_0\big( (D_E)^{\frac{|m|}2}P(D_E)^{\frac{|m|}2}\big)=\sigma_{1}(D_E)^{\frac{|m|}{2}}\sigma_m(P)\sigma_{1}(D_E)^{\frac{|m|}{2}}=\sigma_m(P)|\xi|_g^{-m}. 
\end{equation*}
That is, 
\begin{equation}\label{eq:CM.sigmam-sigma0}
 \sigma_m(P)(x,\xi)=\sigma_0\left(\Phi_m(P)\right)\!(x,\xi)|\xi|_g^m. 
\end{equation}

Combining all this with Lemma~\ref{lem:CM.extension-sigma0} enables us to get  the following result. 

\begin{lemma}\label{lem:CM.extension-sigmam}
 The principal symbol map $\sigma_m:\Psi^{m}(M,E)\rightarrow C^\infty(S^*M;\pi^*\End(E))$ uniquely extends to a continuous $*$-linear map, 
 \begin{equation*}
 \sigma_m: \overline{\Psi^{m}(M,E)} \longrightarrow C\left(S^*M;\pi^*\End(E)\right),  
\end{equation*}
in such a way that~(\ref{eq:CM.sigmam-sigma0}) holds for all $P\in \overline{\Psi^{m}(M,E)}$. 
 \end{lemma}
 
 \begin{remark}
 The fact that $\sigma_m:\overline{\Psi^{m}(M,E)}\rightarrow C(S^*M;\pi^*\End(E))$ is a $*$-linear map means that
 \begin{equation*}
 \sigma_m(P^*)(x,\xi)=\sigma_m(P)(x,\xi)^* \qquad \forall P\in  \overline{\Psi^{m}(M,E)}. 
\end{equation*}
In particular, if $P=P^*\in  \overline{\Psi^{m}(M,E)}$, then $\sigma_m(P)(x,\xi)$ is a Hermitian endomorphism of $E_x$ for all $(x,\xi)\in S^*M$. 
\end{remark}

\begin{remark}
Let $\sK^{(m)}$ be the (closed) subspace of $\sL(L^2_{m/2}(M,E),L^2_{|m|/2}(M,E))$ consisting of compact operators. We then have an exact sequence of Banach spaces, 
\begin{equation*}
 0 \longrightarrow \sK^{(m)} \longrightarrow \overline{\Psi^{m}(M,E)} \stackrel{\sigma_m}{\longrightarrow} C\left(S^*M; \pi^*\End(E)\right)  \longrightarrow 0. 
\end{equation*}
This is essentially the exact sequence mentioned by Atiyah and Singer in~\cite[p.~512]{AS:IEO1}. 
\end{remark}
 
 We are now in a position to prove Theorem~\ref{thm.Intro.Bir-Sol}. 
 
\begin{proof}[Proof of Theorem~\ref{thm.Intro.Bir-Sol}] 
 Let $P\in \overline{\Psi^m(M,E)}$, $m<0$. Set $q=|m|$ and $A=\Phi_m(P)$. Note that $A$ is an operator in $\overline{\Psi^0(M,E)}$ such that $P=(D_E)^{-q/2}A(D_E)^{-q/2}$ and $\sigma_0(A)(x,\xi)=\sigma_m(P)(x,\xi)|\xi|_g^{q}$. Thus, by applying the spectral asymptotics~(\ref{eq:CM.Bir-Sol-muA}) to $A$ and $q=|m|$ we get
 \begin{align*}
  \lim_{j\rightarrow \infty} j^{\frac{q}n} \mu_j(P) & = \lim_{j\rightarrow \infty} j^{\frac{q}n} \mu_j\big((D_E)^{-\frac{q}{2}}A(D_E)^{-\frac{q}{2}}\big)\\
  & =\bigg[ \frac1{n} (2\pi)^{-n} \int_{S^*M} \tr_E\big[ |\sigma_0(A)(x,\xi)|^{\frac{n}{q}} \big]|\xi|_g^{-n}dx d\xi\bigg]^{\frac{q}{n}}\\ 
  & =\bigg[ \frac1{n} (2\pi)^{-n} \int_{S^*M} \tr_E\big[ |\sigma_m(P)(x,\xi)|^{\frac{n}{q}} \big]dx d\xi\bigg]^{\frac{q}{n}}. 
\end{align*}
 This is precisely the singular value asymptotics~(\ref{eq:Intro.Bir-Sol1}).
 
 If in addition $P^*=P$, then $A=\Phi_m(P)$ is selfadjoint. As above, the spectral asymptotics~(\ref{eq:CM.Bir-Sol-selfadjointA}) for $A=\Phi_m(P)$ and $q=|m|$ then yield the eigenvalue asymptotics~(\ref{eq:Intro.Bir-Sol2}). This completes the proof of Theorem~\ref{thm.Intro.Bir-Sol}. 
 \end{proof}

\begin{remark}
 We have deduced Theorem~\ref{thm.Intro.Bir-Sol} from Theorem~\ref{thm:CM.Bir-Sol-A}. Conversely, we get the spectral asymptotics of Theorem~\ref{thm:CM.Bir-Sol-A} for the operators $(D_E)^{-q/2}A(D_E)^{-q/2}$ by applying Theorem~\ref{thm.Intro.Bir-Sol} to $P=(D_E)^{-q/2}A(D_E)^{-q/2}$. Thus, as far as these operators are concerned, Theorem~\ref{thm:CM.Bir-Sol-A} and Theorem~\ref{thm.Intro.Bir-Sol} are equivalent statements. 
\end{remark}

\section{Connes' Trace Theorem}\label{sec:Bir-Sol.Connes} We close this paper with some observations regarding Connes' trace theorem and its versions in~\cite{Co:CMP88} and~\cite{KSZ:JNCG24}. 

First, note that for the spectral triple $(\Psi^0(M,E), L^2(M,E), D_E)$ the integration formulas~(\ref{eq:Part1.Int-form1})--(\ref{eq:Part1.Int-form2}) amount to the following result. 

\begin{proposition}\label{prop:Bir-Sol.integration-PsiDOsA}
 For every $A\in \overline{\Psi^0(M,E)}$, the operators $A(D_E)^{-n}$ and $(D_E)^{-n/2}A(D_E)^{-n/2}$, as well as their absolute values, are spectrally measurable, and we have 
 \begin{gather}\label{eq:CM.integration-PsiDOsA1}
 \bint A (D_E)^{-n} = \bint (D_E)^{-\frac{n}{2}} A (D_E)^{-\frac{n}{2}} = \frac1{n} (2\pi)^{-n} \int_{S^*M} \tr_E\big[\sigma_0(A)(x,\xi) \big]|\xi|_g^{-n} dx d\xi,  \\
 \bint \big| A(D_E)^{-n}\big| = \bint \big|(D_E)^{-\frac{n}{2}} A (D_E)^{-\frac{n}{2}}\big| =  \frac1{n} (2\pi)^{-n} \int_{S^*M} \tr_E\big[|\sigma_0(A)(x,\xi)| \big]|\xi|_g^{-n} dx d\xi.
 \label{eq:CM.integration-PsiDOsA2}
\end{gather}
\end{proposition}

\begin{remark}\label{rmk:Bir-Sol.Equiv-Int-form-CorD}
Under the isomorphism $\Phi_{-n}: \overline{\Psi^{-n}(M,E)}\longrightarrow \overline{\Psi^{0}(M,E)}$ the part of Proposition~\ref{prop:Bir-Sol.integration-PsiDOsA} on the operators $(D_E)^{-n/2}A(D_E)^{-n/2}$ is equivalent to the extension of Connes' trace theorem provided by Corollary~\ref{cor:Intro.Connes-Trace}. 
\end{remark}

In the form stated above, Proposition~\ref{prop:Bir-Sol.integration-PsiDOsA} is an enhancement of the version of Connes' trace theorem of Kordyukov--Sukochev--Zanin~\cite[Theorem~1.5]{KSZ:JNCG24}. 
In~\cite{KSZ:JNCG24} the focus is on strong measurability for operators of the form $A(1+\Delta_g)^{-n/2}$, where $A$ ranges over operators in the $C^*$-subalgebra $\Pi_M\subseteq \overline{\Psi^0(M)}$ and $\Delta_g$ is the (scalar) Laplacian associated with some Riemannian metric $g$ on $M$. We stress that 
\begin{enumerate}
 \item[(a)] Proposition~\ref{prop:Bir-Sol.integration-PsiDOsA} provides spectral measurability, which is stronger than strong measurability. 

\item[(b)] It also deals with the absolute values of $A(D_E)^{-n}$ and $(D_E)^{-n/2}A(D_E)^{-n/2}$. 

\item[(c)] It holds for operators acting on sections of vector bundles without any reference to a specific Riemannian metric. (As mentioned in Remark~\ref{rmk:CM.exact-sequence-KSZ} the $C^*$-algebra $\Pi_M$ agrees with the whole algebra  $\overline{\Psi^0(M)}$.) 
\end{enumerate}
 
Furthermore, in~\cite{KSZ:JNCG24} the integration formula for the operators $A(1+\Delta_g)^{-n/2}$, $A\in \Pi_M$, is stated in the following form, 
 \begin{equation}\label{eq:CM.integration-PsiDOsA1-KSZ}
 \bint A (1+\Delta_g)^{-\frac{n}{2}}= c_n \iint_{T^*M} \sigma_0(A)(x,\xi)e^{-|\xi|^2_g} dxd\xi, 
\end{equation}
 where $c_n$ is an unspecified constant and $dxd\xi$ is the Liouville measure of $T^*M$. It follows from Lemma~\ref{lem:CM.TM-SM} that in the scalar case the r.h.s.\ of~(\ref{eq:CM.integration-PsiDOsA1}) agrees with the r.h.s.\ of~(\ref{eq:CM.integration-PsiDOsA1-KSZ}) with 
$c_n= \Gamma\big(\frac{n}{2}+1\big)^{-1}(2\pi)^{-n}$.  

\begin{remark}\label{rmk:Bir-Sol.MPAG-Roz}
 Combining Birman--Solomyak's Weyl laws with Cwikel-type estimates yields extensions of Connes' trace theorem in other directions, namely, to operators involving $\LlogL$-Orlicz potentials or singular measures (see~\cite{Po:MPAG22, Ro:JST22}). We note that the Cwikel-type estimates of~\cite{Po:MPAG22} for operators $QuP$, where $P,Q\in \Psi^{-n/2}(M,E)$ and $u$ is an $\LlogL$-Orlicz section of $\End(E)$, extend to $P,Q\in \overline{\Psi^{-n/2}(M,E)}$. Combining this with the perturbation theory of Birman--Solomyak and the continuous extensions of the principal symbol maps, we can extend the singular value and eigenvalue asymptotics of~\cite[Theorem~4.1]{Po:MPAG22}, and hence the integration formulas of~\cite[Theorem~6.1]{Po:MPAG22}, to operators $QuP$ with $P,Q\in \overline{\Psi^{-n/2}(M,E)}$. Similarly, Cwikel-type estimates for $L^r$-potentials lead to singular value and eigenvalue asymptotics for operators $PuQ^*$, where $P$ and $Q$ are in suitable closures $\overline{\Psi^{m}(M,E)}$, $m<0$, and $u$ is in a suitable $L^r$-space. 
\end{remark}

The other observation we make is that only an easy elaboration of Connes' original arguments in~\cite{Co:CMP88} is needed if we focus on strong measurability as in~\cite{KSZ:JNCG24}. More precisely, this allows us to get the following weaker version of Corollary~\ref{cor:Intro.Connes-Trace}. 

\begin{proposition}\label{prop:Bir-Sol.Connes-Trace}
Every operator $P\in \overline{\Psi^{-n}(M,E)}$ is strongly measurable, with
 \begin{gather}\label{eq:Bir-Sol.Connes-Trace}
 \bint P= \frac1{n} (2\pi)^{-n} \int_{S^*M} \tr_E\big[\sigma_{-n}(P)(x,\xi) \big] dx d\xi. 
\end{gather}
\end{proposition}
\begin{proof} 
We observe that Connes' arguments for Dixmier traces apply \emph{verbatim} to any normalized positive trace on $\sL_{1,\infty}$. Thus, if $\varphi:\sL_{1,\infty}\rightarrow \C$ is such a trace, then, for all $P\in \Psi^{-n}(M,E)$, we have
 \begin{equation}\label{eq:CM.integration-PsiDOsP-htau}
 \varphi(P)=\frac1{n} (2\pi)^{-n} \int_{S^*M} \tr_E\big[\sigma_{-n}(P)(x,\xi) \big] dx d\xi. 
\end{equation}
 
It follows from Lemma~\ref{lem:CM.extension-sigmam} that the r.h.s.\ of~(\ref{eq:CM.integration-PsiDOsP-htau}) is a continuous linear form on $\overline{ \Psi^{-n}(M,E)}$. Moreover, if $P\in \overline{\Psi^{-n}(M,E)}$, then
\begin{equation*}
 P=(D_E)^{-\frac{n}{2}}\Phi_{-n}(P)(D_E)^{-\frac{n}{2}}. 
\end{equation*}
Recall that $\Phi_{-n}:\overline{ \Psi^{-n}(M,E)}\rightarrow \overline{ \Psi^{0}(M,E)}$ is an isometric isomorphism. Therefore, by using H\"older's inequality for weak Schatten classes (see, e.g., \cite{Si:AMS05, SZ:PAMS21}) we get
 \begin{equation*}
 \|P\|_{1,\infty}\leq 2^{\frac{2}{n}}\big( \big\|(D_E)^{-n/2}\big\|_{2,\infty}\big)^2 \|\Phi_{-n}(P)\|\leq C_E \|P\|_{\overline{ \Psi^{-n}(M,E)}}, 
\end{equation*}
 where the constant $C_E$ does not depend on $P$. This shows that we have a continuous embedding of $\overline{ \Psi^{-n}(M,E)}$ into $\sL_{1,\infty}$. Every positive trace on $\sL_{1,\infty}$ is continuous (see, e.g.,~\cite[Lemma~2.4.12]{LSZ:Book}). It then follows that $P\rightarrow \varphi(P)$ is a continuous linear form on  $\overline{ \Psi^{-n}(M,E)}$.
 
 To sum up, both sides of~(\ref{eq:CM.integration-PsiDOsP-htau}) are continuous linear forms on $\overline{ \Psi^{-n}(M,E)}$ and agree on the dense subspace $\Psi^{-n}(M,E)$. Therefore, they agree on all of $\overline{ \Psi^{-n}(M,E)}$. This completes the proof. 
\end{proof}

\begin{remark}
 For scalar \psidos\ (i.e., in the case $E$ is the trivial line bundle), under the isomorphism $\Phi_{-n}: \overline{\Psi^{-n}(M)}\rightarrow \overline{\Psi^{0}(M)}$ Proposition~\ref{prop:Bir-Sol.Connes-Trace} is equivalent to the version of Connes' trace theorem of~\cite{KSZ:JNCG24}. This shows that the latter can be obtained from a mere elaboration of Connes' original arguments. 
\end{remark}

 %\clearpage

\end{document}